\documentclass[10pt,a4paper,reqno]{amsart}
\usepackage{amsfonts}
\usepackage{amsthm}
\usepackage{amsmath}
\usepackage{mathtools}
\usepackage{amscd}
\usepackage[OT1]{fontenc}
\usepackage[utf8]{inputenc}
\usepackage{t1enc}
\usepackage[mathscr]{eucal}
\usepackage{indentfirst}
\usepackage{graphicx}
\usepackage{graphics}
\usepackage{pict2e}
\usepackage{epic}
\usepackage[dvipsnames,table,xcdraw]{xcolor}
\usepackage{float}
\usepackage{MnSymbol}
\usepackage[nocompress]{cite}
\usepackage{multirow}
\usepackage{booktabs}
\usepackage{pdflscape}
\usepackage{enumitem} 
\usepackage{hyperref}
\usepackage[listings]{tcolorbox}
\tcbuselibrary{breakable}
\numberwithin{equation}{section}
\usepackage[margin=2.9cm]{geometry}
\usepackage{epstopdf}
\renewcommand{\baselinestretch}{1.35} 
\allowdisplaybreaks

\newmuskip\pFqmuskip
\newcommand*\pFq[6][8]{%
	\begingroup 
	\pFqmuskip=#1mu\relax
	\mathchardef\normalcomma=\mathcode`,
	\mathcode`\,=\string"8000
	\begingroup\lccode`\~=`\,
	\lowercase{\endgroup\let~}\pFqcomma
	{}_{#2}F_{#3}{\left[\genfrac..{0pt}{}{#4}{#5};#6\right]}%
	\endgroup
}
\newcommand{\pFqcomma}{{\normalcomma}\mskip\pFqmuskip}

\theoremstyle{plain}
\newtheorem{theorem}{Theorem}[section]
\newtheorem{lemma}[theorem]{Lemma}

\newtheorem{proposition}[theorem]{Proposition}

\theoremstyle{definition}

\newtheorem{remark}[theorem]{Remark}

\newtheorem{example}[theorem]{Example}

\DeclareMathOperator{\Li}{Li}

\renewcommand\div{\operatorname{div}}
\newcommand\M{\mathcal{M}}

\renewcommand\S{\mathcal{S}}
\renewcommand\Im{\operatorname{Im}}
\renewcommand\Re{\operatorname{Re}}
\newcommand\SL{\operatorname{SL}}
\renewcommand\sl{\mathfrak{sl}}

\newcommand\sfR{\mathsf{R}}
\newcommand\sfL{\mathsf{L}}
\newcommand\sfH{\mathsf{H}}
\newcommand\sfC{\mathsf{C}}

\newcommand\SmallMatrix[1]{\ensuremath{\begin{psmallmatrix}#1\end{psmallmatrix}}}

\begin{document}
	
	\title{Integral of meromorphic modular forms via a two-variable kernel}
	
	\author[Kam Cheong Au]{Kam Cheong Au}
	
	\address{University of Cologne \\ Department of Mathematics and Computer Science \\ Weyertal 86-90, 50931 Cologne, Germany} 
	
	\email{kau@uni-koeln.de}
	

	\begin{abstract} 
	We evaluate the real parts of a class of integrals of meromorphic modular forms in terms of real-analytic Eisenstein series, provided the corresponding cusp space is trivial. When the poles lie at CM points and the class group is small, we obtain explicit evaluations in terms of Dirichlet $L$-functions, including examples that have not yet been recorded in the literature. Our method uses a two-variable integration kernel and a creative-telescoping style identity. We also discuss connections to magnetic modular forms, non-critical $L$-values of CM forms, Shintani $L$-functions, and the algebraic theory of polylogarithms.
	\end{abstract}
	
	\maketitle
	\section{Introduction}
	Let $f$ be a cusp form of weight $k$ on the upper half-plane $\mathbb{H}$ with respect to a subgroup $\Gamma \subset \SL_2(\mathbb{Z})$. The arithmetic properties of its periods, i.e., integrals of the form
	\begin{equation}\label{aux_0}\int_0^{i\infty} f(\tau) \tau^j d\tau,\qquad j\in \{0,1,\cdots,k-2\},\end{equation}
	have received considerable attention, for example in Eichler--Shimura theory \cite{bringmann2013eichler,eichler1957verallgemeinerung,shimura1971introduction}. Up to normalization constants, these periods are the critical $L$-values $L(f,j+1)$. \par
	Many works generalize \eqref{aux_0} by relaxing the condition that $f$ is a cusp form, for example through regularization \cite{bruinier2011regularized, bringmann2014special, bringmann2015cycle}. In this article, we focus on convergent integrals. We assume that $f$ vanishes at the cusps $0$ and $\infty$, while allowing poles elsewhere. This leads to interesting phenomena. If all poles lie at cusps, so that $f$ is weakly holomorphic, one can recover Ap\'ery's approximations to $\zeta(3)$ and many other sequences arising in the study of irrationality \cite{beukers1987irrationality,au2026holonomic,zagier2009integral}. \par
	We study examples of \eqref{aux_0} in which $f$ is a meromorphic modular form. We show that, when the cusp space is trivial, the real parts of integrals of certain such forms can be expressed in terms of real-analytic Eisenstein series. The simplest example is
	\begin{equation}\label{intro_0}(2\pi i)^3\int_0^{i\infty}\frac{E_4(z)}{j}\,dz =\frac{5}{32}L_{-3}(2),\end{equation}
	where, for a fundamental discriminant $D$, we write $L_D(s) := \sum_{n\geq 1} \left(\frac{D}{n}\right) n^{-s}$. The integrand is a meromorphic modular form of weight $4$ on $\SL_2(\mathbb{Z})$. It vanishes at both endpoints, and its poles\footnote{The poles lie at elliptic points of order $3$.} avoid the path of integration. Other examples include the following evaluations from Section~\ref{sec:level-one}.
	\begin{align}(2\pi i)^3\int_0^{i\infty}\frac{E_4(z)(19j-27000)}{(j+3375)^2} dz&=\frac{10}{27}L_{-7}(2) \label{aux_0_2}
	\\ (2\pi i)^5\int_0^{i\infty}\frac{E_6(z)}{j}\,dz&=\frac{7}{4}\zeta(3) \nonumber \\
	(2\pi i)^7\int_0^{i\infty}\frac{E_8(z)(j-3072)}{j^2}\,dz 
	&=90 L_{-3}(4). \nonumber\end{align}
	Throughout the article, we consider convergent integrals only and include a factor $(2\pi i)^{k-1}$, where $k$ is the weight of the integrand. Using \eqref{intro_0}, the author recently constructed moments that evaluate to Dirichlet $L$-values \cite{au2026holonomic}. For example, \eqref{intro_0} generalizes to
	$$(2\pi i)^3 \int_0^{i\infty} \frac{E_4(z)}{j^n} dz \in \mathbb{Q} + \mathbb{Q} L_{-3}(2), \qquad n\geq 1.$$
	These moments have curious denominator properties, whose implications for irrationality questions remain unclear \cite{CDT}. Here we focus on integrals that evaluate to pure $L$-values.
	\par
	
	Let $E(\tau,s)$ be the level-one real-analytic Eisenstein series $$E(\tau,s) :=\frac{(\Im\tau)^s}{2\zeta(2s)}\sum_{(m,n)\ne(0,0)}\frac{1}{|m\tau+n|^{2s}}.$$ We obtain the following formula. 
	\begin{example}
		Let $\tau \in \mathbb{H}$. Then the real part of
\begin{equation}\label{intro_1}(2\pi i)^3\int_0^{i\infty}E_4(z)\frac{j(\tau)-1728}{j(\tau)-j(z)} \left( \frac{j(\tau)}{j(\tau)-j(z)} - \frac{1}{3}-\frac{j(\tau)}{2(j(\tau)-1728)} - \frac{E_2^*(\tau)E_4(\tau)}{6E_6(\tau)}\right)\,dz\end{equation}
equals $-\frac{8\pi^2}{3} E(\tau,2)$. 
	\end{example}
	See Section~\ref{sec:level-one} for extensions to other weights and Section~\ref{sec:fricke} for examples on other congruence subgroups. Moreover, the real part is independent of the path, provided it runs from $0$ to $i\infty$ and avoids the poles. Equations \eqref{intro_0} and \eqref{aux_0_2} follow from \eqref{intro_1} by taking $\tau$ to be a CM point of discriminant $-3$ or $-7$, respectively, and substituting the corresponding CM values \cite{borwein1987pi,masser2006elliptic,shimura1971introduction,cohen2021rational}. 
	
	\subsection{Methodology}
	
	Let $k\geq 4$ be even. Our method uses a two-variable function $G(z,\tau)$ of weight $k$ in the first variable and weight $2-k$ in the second. Recall Bol's identity, which states that $D_\tau^{k-1}$ sends a form of weight $2-k$ to one of weight $k$, where $D_\tau := \frac{1}{2\pi i} \frac{d}{d\tau}$. We construct $G(z,\tau)$ so that
	\begin{equation}\label{WZ_prop}D_\tau^{k-1} G(z,\tau) = D_z^{k-1} G(\tau,z).\end{equation}
	We then consider the integral\footnote{Analytic issues like convergence are addressed in the main text.}
	$$I(\tau) := (2\pi i)^{k-1} \int_0^{i\infty} G(z,\tau) dz.$$
	Equation \eqref{WZ_prop} and the fundamental theorem of calculus give
	$$D_\tau^{k-1} I(\tau) = (2\pi i)^{k-1} \int_0^{i\infty} D_z^{k-1} G(\tau,z) dz = \left[\frac{\partial^{k-2}}{\partial z^{k-2}}G(\tau,z)\right]^{i\infty}_0.$$
	In the cases we consider, this boundary term is an Eisenstein series of weight $k$. Hence $I(\tau)$ is an Eichler integral of a weight-$k$ Eisenstein series and formally has weight $2-k$. This agrees with the theoretical prediction of Brown and Fonseca \cite[Remark~8.1]{brown2025single} that integrals of certain meromorphic modular forms are given by Eichler integrals. \par
	Recall the raising operator $$\sfR_k := 2i\frac{\partial}{\partial \tau} + \frac{k}{\Im(\tau)}, \qquad \sfR_k^n := \sfR_{k+2n-2} \circ \cdots\circ \sfR_{k+2} \circ\sfR_k.$$
	As a general principle (Proposition~\ref{prop:eisenstein-primitive}), $\sfR_{2-k}^{k/2-1}I(\tau)$ formally has weight $0$, and its real part is a real-analytic Eisenstein series. We call the application of $\frac{k}{2}-1$ raising operators, which brings the weight to $0$, the \textit{central raise}. The integrand in \eqref{intro_1} is, up to normalization, the central raise of $G(z,\tau)$.
	
	We now state precise conditions under which \eqref{WZ_prop} holds. Theorem~\ref{thm:kernel-bol} proves a more general version involving a real character.
	\begin{theorem}
		Let $\Gamma \subset \SL_2(\mathbb{R})$ be a genus-zero subgroup commensurable with $\SL_2(\mathbb Z)$, let $k \geq 4$ be even, and let $\beta$ be a cusp. Let $t$ be a Hauptmodul with a pole at $\beta$, and let $g$ be the unique, up to a scalar, weight-$k$ Eisenstein series that is nonzero at $\beta$ and vanishes at all other cusps. Define \begin{equation}\label{G_def_intro}G(z,\tau) := \frac{g(z)\left(\frac{Dt}{g}\right)(\tau)}{t(z)-t(\tau)}.\end{equation}
		If the cusp space $\S_k(\Gamma)$ is trivial, then \eqref{WZ_prop} holds.
	\end{theorem}
	
	Under the assumptions of the theorem, Theorem~\ref{thm:raising_int} shows that $$\Re(\sfR_{2-k}^{k/2-1} I(\tau)) = \Re\left((2\pi i)^{k-1} \int_0^{i\infty} \sfR_{2-k,\tau}^{k/2-1} G(z,\tau) dz\right)$$
	equals, up to a simple normalization factor, the real-analytic Eisenstein series evaluated at $s=\frac{k}{2}$. The imaginary part appears to be more delicate. We briefly explore it through a numerical experiment in Section~\ref{sec:polylogarithms}.
	
	\subsection{Relation to Zagier's $f_{k,Q}(z)$}\label{sec:zagier}
	Our work is closely related to two articles by Löbrich and Schwagenscheidt \cite{lobrich2022locally, lobrich2022meromorphic}, in which Zagier's functions $f_{k,Q}$ \cite{bringmann2019regularized,kohnen1984modular,zagier1975modular} play an important role. They are defined by
	$$f_{k,Q_0}(z) := \frac{|D|^{k-1/2}}{\pi} \sum_{Q\in [Q_0]} Q(z,1)^{-k},$$
	where $D<0$ is the discriminant of $Q_0$ and the sum runs over all integral binary quadratic forms equivalent to $Q_0$. These are meromorphic cusp forms of weight $2k$ for $\SL_2(\mathbb{Z})$. Proposition~\ref{prop:elliptic-kernel} illustrates the connection with our kernel. For $\Gamma = \SL_2(\mathbb{Z})$ and $k\in \{4,6,8,10,14\}$, it gives
	$$G(z,\tau) = \frac{(-4)^{k/2-1}}{2\pi} \sum_{\gamma \in \SL_2(\mathbb{Z})} \left(\frac{(\Im \tau)^{k-1}}{(z-\tau)(z-\overline{\tau})^{k-1}}\right) \Bigg|_{z,k} \gamma.$$
	This expression shows that specializing the central raise $\sfR_{\tau}^{k/2-1} G(z,\tau)$ at the CM point corresponding to $Q_0$ gives essentially $f_{k,Q_0}$. \par
	
	In this formulation, the evaluations \eqref{intro_0} and \eqref{aux_0_2}, together with \eqref{intro_1} specialized at a CM point, follow from \cite[Theorem~1.5(a)]{lobrich2022locally}, although they are not stated in this form there. The above expression also suggests a generalization to the case $\S_k(\Gamma) \neq \{0\}$. \par
	Our approach gives a direct conceptual explanation of these evaluations. Keeping $\tau$ generic in \eqref{intro_1} also allows us to apply further differential operators and obtain the results discussed in Section~\ref{sec:non-central-intro}.
	
	\subsection{Non-central raises and non-critical $L$-values of CM forms}\label{sec:non-central-intro}
	Applying a non-central raise can produce a non-critical $L$-value. This phenomenon is less directly visible from the forms $f_{k,D}(z)$, which are already specialized at CM points.
	For example, let $$\Omega := \frac{\Gamma \left(\frac{1}{7}\right) \Gamma \left(\frac{2}{7}\right) \Gamma \left(\frac{4}{7}\right)}{4 \sqrt[4]{7} \pi ^2}$$
	be the Chowla--Selberg factor associated with $\mathbb{Q}(\sqrt{-7})$. Put $\tau_0=\frac{1+\sqrt{-7}}{2}$ and let $$g=\frac12\sum_{u,v\in\mathbb Z}(u\tau_0+v)^2 q^{2u^2+uv+v^2}
	\in\S_3(7,\chi_{-7}),$$
	which is a CM cusp form of weight $3$. The value $L(g,3)$ is a \textit{non-critical} $L$-value. Example~\ref{ex:minus-seven} gives
	\begin{multline}\label{aux_2_intro}
	\frac{560}{\pi}L(g,3)
	=135\,\Omega^{-2}(2\pi i)^3\int_0^{i\infty}\frac{E_4(z)}{j+3375}\,dz\\
	+18\pi^2\Omega^2(2\pi i)^3\int_0^{i\infty}E_4(z)
	\frac{1399j^2-9565425j+6032475000}{(j+3375)^3}\,dz.
\end{multline}
This identity can be compared with the central-raise evaluation \eqref{aux_0_2}. It also suggests a connection to magnetic modular forms\footnote{These are meromorphic modular forms whose $n$-th Fourier coefficient is divisible by $n$.}, studied in \cite{bonisch2024some, pacsol2022magnetic,broadhurst2019magnetic, li2019magnetic, allen2025atkin}. Denote the three weight-$4$ integrands by
$$\begin{aligned}
G_4^{(1)} &:= \frac{E_4(z)}{j+3375}, \\
G_4^{(2)} &:= \frac{E_4(z)(19j-27000)}{(j+3375)^2},\\
G_4^{(3)} &:= \frac{E_4(z)(1399j^2-9565425j+6032475000)}{(j+3375)^3}.
	\end{aligned}$$
	Up to a constant, $G_4^{(2)}$ is magnetic \cite[Theorem~4.14]{zhang2025elliptic}\footnote{All CM specializations of the central raises considered in this article appear to be magnetic, including examples on groups other than $\SL_2(\mathbb{Z})$.}. The forms $G_4^{(1)}$ and $G_4^{(3)}$ are non-magnetic. Zhang \cite{zhang2025elliptic} observed experimentally that their Fourier coefficients are related by a $p$-adic analogue of the Chowla--Selberg factor. Equation \eqref{aux_2_intro} may be an Archimedean counterpart of Zhang's $p$-adic conjecture. Here the pairing of $G_4^{(1)}$ with $G_4^{(3)}$ follows from a computation in $\sl_2(\mathbb{C})$, as shown in Lemma~\ref{lem:non_central}. \par
	
		\subsection{Imaginary parts of the integrals and polylogarithms}\label{sec:polylogarithms}
		Our method gives the real part of the centrally raised integral. For example, in \eqref{intro_1}, let
		$$I(\tau) := (2\pi i)^3\int_0^{i\infty}E_4(z)\frac{j(\tau)-1728}{j(\tau)-j(z)} \left( \frac{j(\tau)}{j(\tau)-j(z)} - \frac{1}{3}-\frac{j(\tau)}{2(j(\tau)-1728)} - \frac{E_2^*(\tau)E_4(\tau)}{6E_6(\tau)}\right)\,dz,$$
		where the path is the positive imaginary axis. Then $\Re(I(\tau))$ equals $-\frac{8\pi^2}{3} E(\tau,2)$. When $\tau$ is a CM point whose ideal class has order $1$ or $2$ and the path avoids the poles, we do not lose any information since $I(\tau)$ itself is real. Numerical experiments suggest a dilogarithm evaluation for the imaginary part when the ideal class has higher order. \par
		Consider $D = -23$, the first negative discriminant with class number $3$. Let $\tau_0 := \frac{1+\sqrt{-23}}{2}, \tau_1 := \frac{1+\sqrt{-23}}{4}.$
		Let $\theta\approx 1.32472$ be the real root of $\theta^3-\theta-1=0$. Then $j(\tau_0)\in L:=\mathbb Q(\theta)$. 
		The value $I(\tau_0)$ is real, and \eqref{intro_1} gives
		$$I(\tau_0) = -\frac{460}{\pi^2} \left( \zeta(2) L_{-23}(2) + 2\frac{\zeta_L(2)}{\zeta(2)}\right) \approx -170.481746166171,$$
		where $\zeta_L(s)$ is the Dedekind zeta function of the cubic field $L$. The same formula gives the real part of
		$$I(\tau_1) \approx -76.129070945344 - 3.377811752066\,i$$
		as $-\frac{460}{\pi^2} \left( \zeta(2) L_{-23}(2) - \frac{\zeta_L(2)}{\zeta(2)}\right)$.
		The imaginary part, however, is not given by our formula and argument. Numerical evaluation suggests that $$-\frac{\sqrt{23}}{480} \Im(I(\tau_1)) \stackrel{?}{=} \Li_2(\theta^{-1}) + \frac{5}{2}\log^2 \theta - \frac{7\pi^2}{60}.$$
		The real part can also be expressed in terms of dilogarithms \cite{zagier1994values, zagier2000classical}. The imaginary part appears to be related to a partial derivative of a two-variable Shintani $L$-function, as in \cite{sato2026enhanced}. This suggests a direction for further investigation.

		\section*{Acknowledgment}
	The author thanks Dr. Pengcheng Zhang for showing me the curious evaluation \eqref{intro_0}, which eventually leads to this article. The author has received funding from the European Research Council (ERC) under the European Union’s Horizon 2020 research and innovation programme (grant agreement No. 101001179).
	
	\section*{Declaration on AI usage}
	The author used GPT-6.2 Astra while preparing this manuscript. Both the author and GPT contributed ideas. For example, Theorem~\ref{thm:kernel-bol} originated with the author, while the $\sl_2(\mathbb{C})$ framework originated with GPT. These contributions were developed together over several weeks of interaction. AI was also used to polish the language and check various integrals numerically.
	
	\section{Preliminaries}\label{sec:preliminaries}
	\subsection{Raising, lowering, and the real structure}
	The framework of $\sl_2(\mathbb{C})$-modules and differential operators simplifies many of our computations and clarifies their structure. In this subsection, we recall the basic definitions and properties. \par
	Let $V$ be an $\sl_2(\mathbb C)$-module. We use the basis $\sfR,\sfL,\sfH$ with commutation relations
	$$[\sfH,\sfR]=2\sfR,\qquad [\sfH,\sfL]=-2\sfL,\qquad [\sfR,\sfL]=\sfH.$$
		\begin{lemma}\label{lem:lowest-weight}
		Let $f\in V$ have weight $w$, so that $\sfH f=wf$. If $\sfL f=0$, then for every integer $r\geq1$,
		$$\sfL\sfR^r f=-r(w+r-1)\sfR^{r-1}f.$$
	\end{lemma}
	\begin{proof}
		A standard $\sl_2(\mathbb C)$-module computation.
	\end{proof}
	
	A \textit{compatible real structure} on $V$ is a conjugate-linear map $\sfC:V\to V$ such that
	$$\sfC^2=1,\qquad \sfC\sfH=-\sfH\sfC,\qquad \sfC\sfR=\sfL\sfC,\qquad \sfC\sfL=\sfR\sfC.$$
	For $v\in V$, we write $\Re v := \frac{1}{2}(v+\sfC v)$.

	Write $\tau=x+iy\in\mathbb H$. Our main example of $V$ is the direct sum of copies of $C^\infty(\mathbb H,\mathbb C)$, indexed by integer weights $w$. On the weight-$w$ component, define \cite[Chapter~5]{bringmann2017harmonic}
	\begin{equation}\label{RLH_def}
	\sfR f = 2i\frac{\partial f}{\partial \tau} + \frac{w}{y}f,\qquad \sfL f = -2iy^2 \frac{\partial f}{\partial \overline{\tau}}, \qquad \sfH f = wf, \qquad \sfC f = y^w \overline{f}.
	\end{equation}
	The operators $\sfR$ and $\sfL$ change the assigned weight by $2$ and $-2$, respectively, and $\sfC$ negates the weight. Sometimes we write $\sfR_w$ and $\sfL_w$ to indicate the initial weight. Thus $\sfR^n$ on weight $w$ means $\sfR_{w+2n-2} \circ \cdots \circ \sfR_w$. On weight $1-n$, Bol's identity is
	$$\sfR^n=(-4\pi)^n D^n=(2i)^n\left(\frac{\partial}{\partial\tau}\right)^n,\qquad D:=\frac{1}{2\pi i}\frac{\partial}{\partial\tau}\quad(n\geq1).$$
	
	\begin{lemma}\label{lem:kernel}
		Fix $c,d \in \mathbb R$ not both zero. For $a,b\in\mathbb Z$, put $$K_{a,b}:= \frac{y^b}{(c\tau+d)^a(c\overline\tau+d)^b}$$
		and assign it weight $a-b$. Then
	$$\sfR K_{a,b}=aK_{a+1,b-1},\qquad \sfL K_{a,b}=bK_{a-1,b+1},\qquad \sfC K_{a,b}=K_{b,a}.$$
\end{lemma}
\begin{proof}
	Straightforward computations. 
\end{proof}

		\begin{lemma}\label{lem:real-polynomial}
		Let $n\geq0$ be an integer. Let $P\in\mathbb R[\tau]$ have degree at most $2n$, and assign it weight $-2n$. Then
		$$\sfR^{2n}P=(2n)!\,\sfC P,\qquad \sfC\sfR^nP=\sfR^nP.$$
		In particular, $\sfR^nP$ is real-valued.
	\end{lemma}
	\begin{proof}
		The polynomials $(\tau-t)^{2n}$ with $t\in\mathbb R$ span $\mathbb R[\tau]_{\leq2n}$. Lemma~\ref{lem:kernel}, applied with $c=1$ and $d=-t$, gives
		$$\sfR^{2n}(\tau-t)^{2n}=(2n)!\,y^{-2n}(\overline\tau-t)^{2n}=(2n)!\,\sfC(\tau-t)^{2n}.$$
		The first identity follows by real linearity. Lemma~\ref{lem:lowest-weight} with $w=-2n$ gives $\sfL\sfR^rP=r(2n+1-r)\sfR^{r-1}P$, and hence
		$$\sfL^n\sfR^{2n}P=\left(\prod_{r=n+1}^{2n}r(2n+1-r)\right)\sfR^nP=(2n)!\,\sfR^nP.$$
		It follows that
		$$\sfC\sfR^nP=\sfL^n\sfC P=\frac{1}{(2n)!}\sfL^n\sfR^{2n}P=\sfR^nP.$$
		The vector $\sfR^nP$ has weight zero, so being fixed by $\sfC$ means that it is real-valued.
	\end{proof}

	\begin{lemma}\label{lem:polynomial-seed}
	For an integer $n\geq0$, assign $(i\tau)^{2n+1}$ weight $-2n$. Then $$\Re\bigl(\sfR^n (i\tau)^{2n+1}\bigr) = -2^{2n} n! y^{n+1}.$$
	\end{lemma}
	\begin{proof}
	Put $F(\tau)=(i\tau)^{2n+1}$ and $U=\Re(\sfR^nF)$. For real $t$, the difference $F(\tau+t)-F(\tau)$ lies in $i\mathbb R[\tau]_{\leq2n}$. Raising commutes with translations, so Lemma~\ref{lem:real-polynomial} gives $U(\tau+t)=U(\tau)$. Thus $U$ depends only on $y$. Each application of $\sfR$ lowers the degree of homogeneity by one, so $U(\lambda\tau)=\lambda^{n+1}U(\tau)$ for $\lambda>0$. Hence $U=Ay^{n+1}$ for some $A\in\mathbb R$.
	At weight zero $\sfC$ is ordinary conjugation. Since $\sfL F=0$, Lemma~\ref{lem:lowest-weight} gives $\sfL^{n+1}\sfR^nF=0$. Applying Bol's identity at weight $-2n$ yields
	\[
	\sfR^{n+1}U
	=\tfrac12\bigl(\sfR^{2n+1}F+\sfC\sfL^{n+1}\sfR^nF\bigr)
	=\tfrac12(2i)^{2n+1}i^{2n+1}(2n+1)!
	=-2^{2n}(2n+1)!.
	\]
	On the other hand, $\sfR_w y^s=(s+w)y^{s-1}$ gives $\sfR^{n+1}y^{n+1}=(2n+1)!/n!$ starting at weight zero. Comparison gives $A=-2^{2n}n!$.
	\end{proof}
	
	The following lemma will be used in Section~\ref{sec:non-central}.
			\begin{lemma}\label{lem:non_central}
		Let $V$ be an $\sl_2(\mathbb{C})$-module with a compatible real structure. Let $k\geq 4$ be even, and write $m=\frac{k}{2}$. Let $f$ have weight $2-k$ and satisfy $\sfL f=0$, and put $F_j = \sfR_{2-k}^j f$. Then
		$$2 \sfR_0^j (\Re F_{m-1}) = F_{m-1+j} + \frac{(m+j-1)!}{(m-j-1)!} \sfC F_{m-1-j},\qquad 0\leq j\leq m-1.$$
	\end{lemma}
	\begin{proof}
		We argue by induction on $j$. The case $j=0$ follows from the definition $\Re = \frac{1}{2}(1+\sfC)$. Suppose the statement holds for some $j<m-1$. Then
		$$\begin{aligned}2\sfR_0^{j+1} (\Re F_{m-1}) &= \sfR \left(  F_{m-1+j} + \frac{(m+j-1)!}{(m-j-1)!} \sfC F_{m-1-j} \right) \\
			&= F_{m+j} + \frac{(m+j-1)!}{(m-j-1)!} \sfR \sfC \sfR^{m-1-j}  f.
		\end{aligned}$$
		Using $\sfR \sfC = \sfC \sfL$ and Lemma~\ref{lem:lowest-weight}, which gives $\sfL \sfR^{m-1-j} f = (m+j) (m-j-1) \sfR^{m-2-j} f$, we obtain
		$ \sfR \sfC \sfR^{m-1-j}  f = (m+j)(m-1-j) \sfC F_{m-2-j},$ completing the proof.
	\end{proof}

	\subsection{An integration kernel}\label{sec:integration-kernel}
	Our approach works on a general group $\Gamma$ with little additional complexity and makes the geometric part of the argument more explicit. For the remainder of the article, we use the following notation.
	\begin{itemize}[leftmargin=*]
	\item $\Gamma \subset \SL_2(\mathbb{R})$ is a genus-zero subgroup commensurable with $\SL_2(\mathbb Z)$, with $-I\in \Gamma$.
	\item $k$ is an even integer with $k\geq 4$.
	\item $\Gamma_\alpha$ is the stabilizer of a cusp $\alpha$.
	\item $\mathcal{A}_k(\Gamma)$ is the space of meromorphic modular forms of weight $k$ on $\Gamma$.
	\item $\chi:\Gamma\to\{\pm1\}$ is a real character satisfying $\chi(-I)=1$.
	\item $\beta$ is a cusp of $\Gamma$ that is singular for $\chi$ (see below).
	\item $t$ is a Hauptmodul of $\Gamma$ with a pole at $\beta$.
	\item $g$ is the unique, up to a scalar, weight-$k$ Eisenstein series in $\M_k(\chi)$ that is nonzero at $\beta$ and vanishes at all other singular cusps.
	\end{itemize}
	
	Let \begin{equation}\label{G_def}G(z,\tau) := \frac{g(z)\left(\frac{Dt}{g}\right)(\tau)}{t(z)-t(\tau)}.\end{equation}
	It has weight $k$ in the first variable and weight $2-k$ in the second, with character $\chi$ in both variables. We prove the following identity.
	\begin{theorem}\label{thm:kernel-bol}
		Suppose that $\S_k(\chi)=\{0\}$. Then $$D_\tau^{k-1} G(z,\tau) = D_z^{k-1} G(\tau,z).$$
	\end{theorem}
	
	The proof uses divisors of meromorphic modular forms, with fractional valuations allowed at elliptic points, as in \cite[Chapter~3]{diamond2005first} or \cite[Chapter~2]{shimura1971introduction}. \par
	For a divisor $\mathcal{D}$ on $X(\Gamma)$, set $$\mathcal{L}_k(\mathcal{D}) := \{f\in \mathcal{A}_k(\Gamma) \mid \div(f) \geq -\mathcal{D}\} \cup \{0\}.$$
	This is a finite-dimensional complex vector space. Denote its dimension by $\ell_k(\mathcal{D}) := \dim \mathcal{L}_k(\mathcal{D})$.
	For any fixed nonzero element $f\in \mathcal{A}_k(\Gamma)$, we have
	$$\ell_k(\mathcal{D}) = \ell_0(\mathcal{D} + \div(f )) = \ell_0(\lfloor \mathcal{D} + \div(f )\rfloor),$$
	where the floor is applied componentwise to yield an integral divisor.

	For a character $\chi: \Gamma\to S^1$ and $k\geq 4$, there exists an element of $\mathcal{A}_k(\chi)$ with a nonzero constant term at a cusp $\alpha$ if and only if $\chi$ is trivial on $\Gamma_\alpha$ \cite[Corollary~8.2.6]{cohen2017modular}. Such cusps are called \textit{singular} for $\chi$. Let $C_\chi$ be the divisor consisting of the singular cusps, with one representative from each cusp class,
	$$C_\chi := \sum_{\alpha: \chi(\Gamma_\alpha) = \{1\}} (\alpha).$$
	Then $$\dim \S_k(\chi) = \ell_0(\lfloor \div g \rfloor - C_\chi).$$
	
	\begin{lemma}\label{lemma:h_poles}
		Let $g \in \M_k(\chi)$ be the unique, up to a scalar, weight-$k$ Eisenstein series that is nonzero at $\beta$ and vanishes at all other cusps. If $\S_k(\chi)=\{0\}$, then $\left\lfloor \div g \right\rfloor = C_\chi - (\beta)$ and $\lfloor\div \frac{Dt}{g}\rfloor=-(\beta)$.
	\end{lemma}
	\begin{proof}
		For any Hauptmodul on any $\Gamma$, we have \cite[Proposition~2.16]{shimura1971introduction}
		$$\div(Dt) = C-2(\beta) + \sum_P \frac{e_P-1}{e_P}(P), \qquad C:= \sum_{\alpha} (\alpha).$$
		Write $Z := \lfloor \div g \rfloor - C_\chi + (\beta)$, which is an effective integral divisor. We have $$\dim \S_k(\chi) = \ell_0(\lfloor \div g \rfloor - C_\chi) = \ell_0(Z - (\beta)).$$
		By Riemann--Roch on a genus-zero curve, this dimension equals $\deg Z$. Thus $Z = 0$, or equivalently $\lfloor \div g \rfloor = C_\chi - (\beta)$, proving the first assertion. Consequently, the order of vanishing of $g$ at an elliptic point $P$ satisfies $0\leq v_P(g) \leq e_P-1$, and at a nonsingular cusp $\alpha$ we have $0\leq v_\alpha(g) < 1$. Hence
		$$\left\lfloor \div \frac{Dt}{g} \right\rfloor = \left\lfloor C-2(\beta)+ \sum_{P} \frac{e_P-1}{e_P} (P) - \div g \right\rfloor = C_\chi-2(\beta) - \lfloor \div g \rfloor = -(\beta),$$
		which proves the second assertion.
	\end{proof}
	
	\begin{proof}[Proof of Theorem \ref{thm:kernel-bol}]
		Let $H(z,\tau):=D_\tau^{k-1}G(z,\tau)-D_z^{k-1}G(\tau,z)$. Since $\chi$ is real, Bol's identity implies that $H$ is modular of weight $k$ with character $\chi$ in each variable. First, we claim that $H$ is holomorphic on $\mathbb H^2$. Lemma~\ref{lemma:h_poles} implies that $\frac{Dt}{g}$ is analytic on $\mathbb H$, so the possible singularities of $G$ arise from the denominator $t(z)-t(\tau)$. Thus the possible singularities of $H$ lie on $$\bigcup_{\gamma\in\Gamma}\{(z,\tau)\in\mathbb H^2:z=\gamma\tau\}.$$ To prove that $H$ is holomorphic on $\mathbb H^2$, we compare the principal parts near the diagonal. Near a generic point with $\tau=z$,
		$$G(z,\tau)=\frac{1}{2\pi i(z-\tau)}+(\text{a holomorphic function}).$$
		Hence $$D_\tau^{k-1} G(z,\tau) = \frac{(k-1)!}{(2\pi i)^k (z-\tau)^k} + (\text{a holomorphic function}).$$
		Similarly, $G(\tau,z)=\frac{1}{2\pi i(\tau-z)}+(\text{a holomorphic function})$ implies $$D_z^{k-1}G(\tau,z)=\frac{(k-1)!}{(2\pi i)^k(\tau-z)^k}+(\text{a holomorphic function}).$$
		Since $k$ is even, the principal parts agree. Modularity extends this cancellation to every $\Gamma$-translate of the diagonal, so $H(z,\tau)$ is holomorphic on $\mathbb H^2$. We next analyze its behavior at the cusps. \par
		Fix a generic $\tau\in\mathbb H$. The function $G(z,\tau)$ vanishes at every cusp in the variable $z$. Indeed, it belongs to $\mathcal A_k(\chi)$, so it vanishes at each nonsingular cusp. At a singular cusp other than $\beta$, it vanishes because $g(z)$ does. At $\beta$, the function $g(z)$ is holomorphic and $t(z)$ has a pole, so $G(z,\tau)$ again vanishes. \par
		The function $D_\tau^{k-1}G(z,\tau)$ therefore vanishes at all cusps in $z$. The same holds for $D_z^{k-1}G(\tau,z)$, since differentiation kills the constant terms in Fourier expansions. Hence, for generic $\tau\in\mathbb H$, the difference $H(z,\tau)$ lies in $\S_k(\chi)$. Our assumption forces this space to be trivial, so $H(z,\tau)=0$.
	\end{proof}
	
	We require the following lemma in Section~\ref{sec:kernel-integrals}.
		\begin{lemma}\label{lemma:G_cusp_behaviour}
		(a) For a fixed generic $\tau \in \mathbb{H}$, as a weight $k$ meromorphic modular form in $z$, $G(z,\tau)$ vanishes at all cusps. \\
		(b) Assume $\S_k(\chi)=\{0\}$ and let $\alpha$ be a singular cusp. For fixed generic $z$, the constant term of $G(z,\tau)$ in its second variable at $\alpha$ is given by
		$$\bigl(G(z,\cdot)|_{2-k}\sigma_\alpha\bigr)(\tau)
		=E_{\alpha,\chi}(z)+O_\tau(e^{-2\pi\Im \tau}),\qquad \Im \tau\to\infty.$$
	\end{lemma}
	\begin{proof}
		(a) We have seen this in the proof of Theorem \ref{thm:kernel-bol}. \\
		(b) Put $q=e^{2\pi i \tau}$. If $\alpha$ is inequivalent to $\beta$, the Hauptmodul and the simple cusp zero of $g$ give
		$$
		t(\sigma_\alpha \tau)=t_\alpha+a_\alpha q+O(q^2),\qquad
		(g|_k\sigma_\alpha)(\tau)=b_\alpha q+O(q^2),\qquad a_\alpha b_\alpha\ne0.$$
		Since $\frac{Dt}{g}\big|_{2-k}\sigma_\alpha=D_\tau(t\circ\sigma_\alpha)/(g|_k\sigma_\alpha)$, we obtain
		$$\bigl(G(z,\cdot)|_{2-k}\sigma_\alpha\bigr)(\tau)
		=B_\alpha(z)+O_\tau(e^{-2\pi\Im \tau}),\qquad \Im \tau\to\infty,\qquad B_\alpha(z) :=\frac{a_\alpha}{b_\alpha}\,
		\frac{g(z)}{t(z)-t_\alpha}.$$
		Since $B_\alpha\in\M_k(\chi)$ has constant term $1$ at $\alpha$ and $0$ at all inequivalent cusps, we have $B_\alpha-E_{\alpha,\chi}\in\S_k(\chi)=\{0\}$. If $\alpha$ is equivalent to $\beta$, write
		$$t(\sigma_\alpha \tau) = t_\alpha q^{-1} + O(1), \qquad (g|_k \sigma_\alpha)(\tau) = b_\alpha + O(q).$$ The simple pole of $t$ gives $$\bigl(G(z,\cdot)|_{2-k}\sigma_\alpha\bigr)(\tau)
		=\frac{g(z)}{b_\alpha}+O_\tau(e^{-2\pi\Im \tau}),\qquad \Im \tau\to\infty.$$
		The form $g/b_\alpha$ has constant term $1$ at $\alpha$ and vanishes at the other cusps, so $g/b_\alpha=E_{\alpha,\chi}$ by the triviality of the cusp space.
	\end{proof}
	
	The following result illustrates the connection to Zagier's $f_{k,D}(z)$ discussed in Section~\ref{sec:zagier}. See also \cite[Section~3.2]{lobrich2022meromorphic}.
	\begin{proposition}\label{prop:elliptic-kernel}
	Retain the notation of this subsection, write $k=2m\geq4$, and suppose that $\S_k(\chi)=\{0\}$. For $0\leq\ell<m$, put
	$$p_{m,\ell}(z,\tau)=
	\frac{(\Im \tau)^{m+\ell}}{(z-\tau)^{m-\ell}(z-\bar\tau)^{m+\ell}},
	\qquad
	H_{m,\ell}(z,\tau)=
	\sum_{\gamma\in\Gamma}\overline{\chi(\gamma)}
	\bigl(p_{m,\ell}(\,\cdot\,,\tau)|_{2m}\gamma\bigr)(z).$$
	Then
	$$G(z,\tau)=\frac{(-4)^{m-1}}{2\pi}\,H_{m,m-1}(z,\tau).$$
	\end{proposition}
	\begin{proof}[Proof sketch]
	The sum defining $H_{m,m-1}(z,\tau)$ converges absolutely outside the singular set $z\in\Gamma\tau$ and vanishes at every cusp, by an argument similar to that in \cite[Proposition~2.1]{bengoechea2015meromorphic}. Write $H=H_{m,m-1}$.

	Fix a generic $\tau$. The proof of Theorem~\ref{thm:kernel-bol} gives, near the diagonal, $$G(z,\tau)=\frac{1}{2\pi i(z-\tau)}+(\text{a holomorphic function}).$$
	Only the terms $\gamma=\pm I$ contribute to the principal part of $H$ there. Direct comparison shows that the principal parts of $G$ and $\frac{(-4)^{m-1}}{2\pi}H$ agree. Modularity gives the same conclusion at the other points of $\Gamma\tau$, and there are no other poles. Both functions vanish at every cusp in $z$, by Lemma~\ref{lemma:G_cusp_behaviour}(a) for $G$. Their difference therefore belongs to $\S_k(\chi)=\{0\}$.
	\end{proof}

	For $\Gamma=\SL_2(\mathbb Z)$ and $\chi=1$, write $G_{2m}=G$ to indicate its weight $2m$ in $z$. Applying Lemma~\ref{lem:kernel} to the proposition shows that, if $\tau_Q$ corresponds to a binary quadratic form $Q$ of discriminant $D<0$, then
	$$f_{m,Q}(z)=
	\frac{(-1)^{m-1}|D|^{(m-1)/2}}
	{2^{m-2}(m-1)!\,e_Q}\,
	\left.\mathsf R_\tau^{m-1}G_{2m}(z,\tau)\right|_{\tau=\tau_Q},$$
	where $e_Q$ is the elliptic order of the $\tau_Q$.
	
	\subsection{Eichler integrals of Eisenstein series}
	We retain the notation of Section~\ref{sec:integration-kernel}. For each cusp $\alpha$ that is singular for $\chi$, fix a \emph{width-one scaling matrix} $\sigma_\alpha\in\SL_2(\mathbb R)$ satisfying
	\begin{equation}\label{eq:width-one-scaling}
		\sigma_\alpha\infty=\alpha,\qquad
		\sigma_\alpha^{-1}\Gamma_\alpha\sigma_\alpha=\left\{\pm \SmallMatrix{1&n\\0&1}:n\in\mathbb Z\right\}.
	\end{equation}
	Then we define the holomorphic and real-analytic Eisenstein series by
	$$E_{\alpha,\chi}(\tau) := \sum_{\gamma \in \Gamma_\alpha \backslash \Gamma} \overline{\chi(\gamma)} (1|_k \sigma_\alpha^{-1}\gamma)(\tau), \qquad \mathscr{E}_{\alpha,\chi}(\tau,s) := \sum_{\gamma \in \Gamma_\alpha \backslash \Gamma} \overline{\chi(\gamma)} \Im(\sigma_\alpha^{-1} \gamma \tau)^s\quad(\Re s>1).$$
	They are independent of the width-one scaling matrix $\sigma_\alpha$.
	
	\begin{proposition}\label{prop:eisenstein-primitive}
		There exists an Eichler integral $\mathcal J_{\alpha,\chi}$ of $E_{\alpha,\chi}$, assigned weight $2-k$, such that
		$$D^{k-1}\mathcal{J}_{\alpha,\chi} =E_{\alpha,\chi},\qquad \Re(\sfR^{k/2-1}\mathcal{J}_{\alpha,\chi})=C_k\mathscr{E}_{\alpha,\chi}(\tau,\frac{k}{2}),$$
		where $C_k=-\dfrac{(4\pi)^{k-1}(\frac{k}{2}-1)!}{2(k-1)!}$.
	\end{proposition}
	\begin{proof}
		We prove the result in three steps of increasing generality. \\
		\underline{Step 1. The case $\chi=1$, $\alpha=\infty$, with cusp width $1$.} \\
		In this case we can take $\sigma_\infty = I$. Denote the Eisenstein series by $E_\infty$ and $\mathscr{E}_\infty$. Choose representatives $\delta=\SmallMatrix{a_\delta&b_\delta\\c_\delta&d_\delta}$ of the nonidentity double cosets in $\Gamma_\infty\backslash\Gamma/\Gamma_\infty$, with $c_\delta>0$ and $0\leq d_\delta/c_\delta<1$. Then the left cosets $\Gamma_\infty\backslash \Gamma$ are represented by $I$ and the matrices $\delta T^\ell$, with $\ell\in\mathbb Z$. Consequently,
		$$E_\infty(\tau) =1+\sum_{\delta} \sum_{\ell\in\mathbb Z}\frac{1}{(c_\delta(\tau+\ell)+d_\delta)^k}, \qquad \mathscr{E}_\infty(\tau,s)=y^s+\sum_{\delta} \sum_{\ell\in\mathbb Z} \frac{y^s}{|c_\delta(\tau+\ell) +d_\delta|^{2s}}.$$
		Define
		$$\mathcal J_\infty(\tau):=\frac{(2\pi i)^{k-1}}{(k-1)!} \left[\tau^{k-1}-\pi\sum_{\delta} c_\delta^{-k}\cot\left(\pi\left(\tau+\frac{d_\delta}{c_\delta}\right)\right)\right].$$
		This series of holomorphic functions converges locally uniformly. Indeed, the cotangents are uniformly bounded on compact subsets of $\mathbb H$, while
		$$\sum_\delta c_\delta^{-k}\ll \sum_\delta|c_\delta i+d_\delta|^{-k}<\infty,$$
		by the absolute convergence of the Eisenstein sum. Using the identity\footnote{Here $\sum_{\ell\in\mathbb Z}$ means $\lim_{M\to\infty}\sum_{\ell=-M}^M$.}
		$$\sum_{\ell \in \mathbb{Z}}\frac{1}{c^{k-1}(c(\tau+\ell)+d)}
		=\frac{\pi}{c^k}\cot\left(\pi\left(\tau+\frac dc\right)\right),$$
		we see that $D^{k-1}\mathcal J_\infty=E_\infty$.
		
		To prove the second assertion, write $\Phi=(i\tau)^{k-1}$. For any $\gamma=\SmallMatrix{a&b\\c&d}\in\SL_2(\mathbb R)$ with $c\neq0$, we have
		$$(\Phi|_{2-k}\gamma)(\tau)=i^{k-1} \frac{(a\tau+b)^{k-1}}{c\tau+d}=-\frac{i^{k-1} }{c^{k-1}(c\tau+d)}+iP_\gamma(\tau),\qquad P_\gamma\in\mathbb R[\tau]_{\leq k-2}.$$
		Lemma~\ref{lem:real-polynomial} gives $\Re(\sfR^{k/2-1}(iP_\gamma))=0$. Since raising intertwines the slash actions, Lemma~\ref{lem:polynomial-seed} gives
		$$\Re\!\left(\sfR^{k/2-1}\frac{-i^{k-1}}{c^{k-1}(c\tau+d)}\right)
		=\bigl(\Re(\sfR^{k/2-1}\Phi)|_0\gamma\bigr)(\tau)
		=-2^{k-2}(k/2-1)!\,\frac{y^{k/2}}{|c\tau+d|^k}.$$
		Thus the expression
		$$\mathcal J_\infty(\tau)=\frac{(2\pi i)^{k-1}}{(k-1)!} \left[\tau^{k-1}-
		\sum_\delta \sum_{\ell\in \mathbb{Z}}
		\frac{1}{c_\delta^{k-1}\bigl(c_\delta(\tau+\ell)+d_\delta\bigr)}\right]$$
		implies
		$$\Re(\sfR^{k/2-1}\mathcal J_\infty)
		=C_k\left[y^{k/2}+\sum_\delta\sum_{\ell\in\mathbb Z}
		\frac{y^{k/2}}{|c_\delta(\tau+\ell)+d_\delta|^k}\right]
		=C_k\mathscr E_\infty(\tau,\frac{k}{2}).$$
		\underline{Step 2. The case $\chi=1$ and an arbitrary cusp $\alpha$.} \\
		For a general cusp $\alpha$, take $\delta=\sigma_\alpha$ and temporarily indicate the group in the notation. The cusp $\infty$ of $\delta^{-1}\Gamma\delta$ has width one. Conjugating the cosets gives $E_{\Gamma,\alpha}|_k\delta=E_{\delta^{-1}\Gamma\delta,\infty}$ and the corresponding weight-zero identity for $\mathscr E$. Thus by Step 1, there exists an Eichler integral $\mathcal J$ of $E_{\delta^{-1}\Gamma\delta,\infty}$ such that
		$$\Re(\sfR^{k/2-1} \mathcal{J}) = C_k \mathscr{E}_{\delta^{-1}\Gamma\delta,\infty}(\tau,\frac{k}{2}).$$
		We may therefore take $\mathcal J_\alpha=\mathcal J|_{2-k}\delta^{-1}$. \\
		\underline{Step 3. The case of an arbitrary real character $\chi$.} \\
		Let $\Gamma'=\ker\chi$, a finite-index subgroup of $\Gamma$. Then $$E_{\alpha,\chi}
		=\sum_{\delta\in \Gamma' \backslash \Gamma}\overline{\chi(\delta)}
			\bigl(E_\alpha|_k\delta\bigr).$$
		Here the unadorned Eisenstein series are those for $\Gamma'$. By Step~2, applied to $\Gamma'$, there exists $\mathcal J_\alpha$ such that $D^{k-1}\mathcal J_\alpha=E_\alpha$ and $\Re(\sfR^{k/2-1}\mathcal J_\alpha)=C_k\mathscr E_\alpha(\tau,\frac{k}{2})$. Setting
		$$\mathcal{J}_{\alpha,\chi} := \sum_{\delta\in \Gamma' \backslash \Gamma}\overline{\chi(\delta)}
		\bigl(\mathcal{J}_\alpha|_{2-k}\delta\bigr)$$
		completes the proof.
	\end{proof}
	This proposition appears closely related to \cite[Proposition~4.1]{brown2018class}. See also \cite[Proposition~2.1]{sato2026enhanced}.

	\section{Integrals of the two-variable kernel $G(z,\tau)$}\label{sec:kernel-integrals}
	We retain the notation of Section~\ref{sec:preliminaries}. Recall the two-variable function defined in \eqref{G_def}, $$G(z,\tau)=\frac{g(z)\left(\frac{Dt}{g}\right)(\tau)}{t(z)-t(\tau)}.$$
	Assume $\S_k(\chi)=\{0\}$. For a finite cusp $\alpha$, orient the geodesic $\ell_\alpha=\alpha+i\mathbb R_{>0}$ from $\alpha$ to $i\infty$ and put
	$$I_\alpha(\tau)=\frac{(2\pi i)^{k-1}}{(k-2)!}\int_{\ell_\alpha}G(z,\tau)\,dz.$$
	By Lemma~\ref{lemma:G_cusp_behaviour}(a), the integral converges at both endpoints and is holomorphic on each connected component of $$\mathcal T_\alpha :=\mathbb H\setminus\bigcup_{\gamma\in\Gamma}\gamma\ell_\alpha.$$

	Write $\sigma_\alpha =\begin{pmatrix}a_\alpha&b_\alpha\\c_\alpha&d_\alpha\end{pmatrix}$. At a nonsingular cusp we set $E_{\alpha,\chi}=\mathscr E_{\alpha,\chi}=0$.

	\begin{theorem}\label{thm:raising_int}
	For every finite cusp $\alpha$, the function $\Re(\sfR^{k/2-1}I_\alpha)$ extends real-analytically to $\mathbb H$, and
	$$\Re\!\left(\sfR^{k/2-1}_{2-k} I_\alpha(\tau)\right)
	=\frac{(4\pi)^{k-1}(\frac{k}{2}-1)!}{2(k-1)!}\,
	c_\alpha^{k-2}\,\mathscr E_{\alpha,\chi}(\tau,\frac{k}{2}).$$
	\end{theorem}
	\begin{proof}
	For a field $K$, let $K[\tau]_n$ denote the $K$-vector space of polynomials of degree at most $n$. We first show that $I_\alpha(\tau)$ is, up to a constant factor, an Eichler integral of $E_{\alpha,\chi}$. Indeed,
	$$\begin{aligned}D_\tau^{k-1} I_\alpha(\tau) &=  \frac{(2\pi i)^{k-1}}{(k-2)!} \int_{\ell_\alpha} D_\tau^{k-1} G(z,\tau) dz \\ &=  \frac{(2\pi i)^{k-1}}{(k-2)!} \int_{\ell_\alpha} D_z^{k-1} G(\tau,z) dz, \qquad \text{ by Theorem} \ref{thm:kernel-bol}\\
	&= \frac{1}{(k-2)!} \left(\lim_{z\to i\infty} \frac{\partial^{k-2}}{\partial z^{k-2} } G(\tau,z) - \lim_{z\to \alpha} \frac{\partial^{k-2}}{\partial z^{k-2} } G(\tau,z)\right),\end{aligned}$$
	by the fundamental theorem of calculus. Since $G(\tau,z)$ is analytic at $z=i\infty$, the first limit is zero, as differentiation kills the constant term of its Fourier expansion. By \cite[Lemma~2.2]{au2026holonomic}, the second limit is $(k-2)!c_\alpha^{k-2}E_{\alpha,\chi}(\tau)$\footnote{Apply $\sigma_\alpha$ and the modular transformation law to transfer the behavior at $\alpha$ to $\infty$, then examine the Fourier expansion there.}. Hence $$D_\tau^{k-1}I_\alpha(\tau)=-c_\alpha^{k-2}E_{\alpha,\chi}(\tau).$$
	Let $\mathcal J_{\alpha,\chi}$ be the primitive of Proposition~\ref{prop:eisenstein-primitive}. Since $D_\tau^{k-1} \mathcal{J}_{\alpha,\chi} = E_{\alpha,\chi}$, on each component $\Omega$ of $\mathcal T_\alpha$, there is a polynomial $P_\Omega \in \mathbb{C}[\tau]_{k-2}$ such that
	$$I_\alpha(\tau)+c_\alpha^{k-2}\mathcal J_{\alpha,\chi}(\tau)=(2\pi i)^{k-1}P_\Omega(\tau).$$
	It suffices to show that $P_\Omega\in\mathbb R[\tau]$. Indeed,
	$$\sfR^{k/2-1}(I_\alpha+c_\alpha^{k-2}\mathcal J_{\alpha,\chi}) = (2\pi i)^{k-1} (\sfR^{k/2-1} P_\Omega)(\tau).$$
	Lemma~\ref{lem:real-polynomial} implies that $(\sfR^{k/2-1}P_\Omega)(\tau)$ is real for every $\tau\in\mathbb H$. Since $(2\pi i)^{k-1}$ is purely imaginary, we obtain $$\Re(\sfR^{k/2-1}I_\alpha)=-c_\alpha^{k-2}\Re(\sfR^{k/2-1}\mathcal J_{\alpha,\chi}).$$ Proposition~\ref{prop:eisenstein-primitive} evaluates the right-hand side as the required real-analytic Eisenstein series. \par
	
	It remains to show that $P_\Omega$ has real coefficients. Crossing a translated integration geodesic changes $\frac{(k-2)!}{(2\pi i)^{k-1}}I_\alpha(\tau)$ by a residue of the form
$$2\pi i\,\mathop{\rm Res}_{z=\gamma\tau}G(z,\tau)
	=\chi(\gamma)(c\tau+d)^{k-2},\qquad \gamma=\SmallMatrix{a&b\\c&d}.$$
	This belongs to $\mathbb R[\tau]_{\leq k-2}$. Moving to another component of $\mathcal T_\alpha$ therefore changes only the real part of $P_\Omega$. We may write $P_\Omega=A_\Omega+iQ$, where $A_\Omega$ and $Q$ have real coefficients and $Q$ is independent of $\Omega$.

	By Lemma~\ref{lem:real-polynomial} again,
	\[
	\Re\!\left(\sfR^{k/2-1}(I_\alpha+c_\alpha^{k-2}\mathcal J_{\alpha,\chi})\right)
	=i(2\pi i)^{k-1}\sfR^{k/2-1}Q.
	\]
	The left-hand side is invariant under $\Gamma':=\ker\chi$ by the transformation law of $I_\alpha$ in $\tau$ and Proposition~\ref{prop:eisenstein-primitive}. Since raising intertwines the slash actions, $$\sfR^{k/2-1}(Q|_{2-k}\gamma-Q)=0,\qquad\gamma\in\Gamma'.$$
	Since $\sfR^{k/2-1}_{2-k}$ is injective on $\mathbb R[\tau]_{k-2}$, we have $Q|_{2-k}\gamma=Q$ for every $\gamma\in\Gamma'$. As $\Gamma'$ is commensurable with $\SL_2(\mathbb Z)$, this forces $Q=0$. Thus $P_\Omega$ has real coefficients.
	\end{proof}
	
	\begin{remark}
	(a) The proof also applies to an arbitrary path from $\alpha$ to $i\infty$ that avoids the poles. Changing the path changes the centrally raised integral by a purely imaginary number, so the real part remains unchanged. \\
	(b) We may also consider the other critical values,
	$$I_{\alpha,j}(\tau) := \int_{\ell_\alpha}G(z,\tau) z^j\,dz,\qquad j\in\{0,1,\cdots,k-2\}.$$
	The case $j=0$ considered above corresponds to $j=k-2$ after replacing $\Gamma$ by $S\Gamma S^{-1}$, where $S=\SmallMatrix{0&-1\\1&0}$. For the remaining cases, the proof adapts to give \cite[Lemma~2.2]{au2026holonomic} $$D_\tau^{k-1}I_{\alpha,j}=0,\qquad 1\leq j\leq k-3.$$
	So $\Re\!\left(\sfR^{k/2-1}_{2-k} I_{\alpha,j}(\tau)\right) = 0$. 
	\end{remark}
	
	\section{Some numerical examples}
	\subsection{On $\SL_2(\mathbb{Z})$}\label{sec:level-one}
	Let $\Gamma=\SL_2(\mathbb Z)$ and $k\in\{4,6,8,10,14\}$. The kernel \eqref{G_def} is
	$$G(z,\tau)=-\frac{E_k(z) \frac{E_{14-k}}{\Delta}(\tau)}{j(z)-j(\tau)}.$$
	The central raise $\sfR_\tau^{k/2-1}G(z,\tau)$ has weight zero in $\tau$. We use the weight-zero functions
	$$U := \frac{j(\tau)}{j(\tau)-1728},\qquad \psi := \frac{E_2^*(\tau)E_4(\tau)}{E_6(\tau)}.$$
	Put $X:=\frac{j(\tau)}{j(\tau)-j(z)}$, which also depends on $z$. For $k=4,6,8$, the central raises are
	$$\sfR_\tau^{k/2-1}G(z,\tau)
	=(-4\pi)^{k/2-1}(\frac{k}{2}-1)!\,E_k(z)\,
	\frac{X}{U^{\lfloor k/4\rfloor}}P_k(X,U,\psi).$$
	The three polynomials are
	\begin{align*}
	P_4 & = X-\frac{\psi+3U+2}{6},\qquad P_6 = X^2-\frac{\psi+U+4}{4}X+\frac{3\psi^2+12\psi+13U+8}{72},\\
	P_8 & = X^3-\frac{\psi+3U+2}{3}X^2
	+\frac{15\psi^2+(54U+24)\psi+27U^2+124U+8}{216}X\\
	&\quad-\frac{5\psi^3+15U\psi^2+27U\psi+16U^2+9U}{432}.
	\end{align*}
	Let $E(\tau,s)$ denote the level-one real-analytic Eisenstein series,
	\begin{equation}\label{SL2_eis}E(\tau,s) :=\frac{(\Im\tau)^s}{2\zeta(2s)}\sum_{(m,n)\ne(0,0)}\frac{1}{|m\tau+n|^{2s}}.\end{equation}
	Then Theorem~\ref{thm:raising_int} gives
	\begin{align}
		\Re\left((2\pi i)^3\int_0^{i\infty}E_4(z) \frac{j(\tau)-1728}{j(\tau)-j(z)} P_4(X,U,\psi)\,dz\right)
		&=-\frac{8\pi^2}{3} E(\tau,2),\label{aux_1}\\
		\Re\left((2\pi i)^5\int_0^{i\infty}E_6(z) \frac{j(\tau)-1728}{j(\tau)-j(z)} P_6(X,U,\psi)\,dz\right)
		&=\frac{32\pi^3}{5} E(\tau,3).\label{aux_6}
 	\end{align}

	For a CM lattice $\mathbb Z+\mathbb Z\tau$ of fundamental discriminant $D$, let $C$ be its ideal class and let $w_D$ be the number of units. Then $E(\tau,s)$ is proportional to the partial zeta function for $C^{-1}$,
$$ E(\tau,s)=\frac{w_D}{2\zeta(2s)}\left(\frac{\sqrt{|D|}}{2}\right)^s\zeta_{C^{-1}}(s).$$
	When the class number is one, we have $\zeta_C(s)=\zeta(s)L_D(s)$.

	\begin{table}[htbp]
	\centering
	\renewcommand{\baselinestretch}{1}
	\fontsize{6}{7.5}\selectfont
	\setlength{\tabcolsep}{3pt}
	\renewcommand{\arraystretch}{1.05}
	\begin{tabular}{@{}c|*{7}{c}@{}}
	\toprule
	$D$ & $-3$ & $-4$ & $-7$ & $-8$ & $-11$ & $-12$ & $-16$\\
	$j$ & $0$ & $1728$ & $-15^3$ & $20^3$ & $-32^3$ & $2\cdot30^3$ & $66^3$\\
	$\psi$ & $0$ & -- & $5/21$ & $5/14$ & $32/77$ & $5/11$ & $11/21$\\
	\midrule
	$D$ & $-19$ & $-27$ & $-28$ & $-43$ & $-67$ & $-163$ & \\
	$j$ & $-96^3$ & $-3\cdot160^3$ & $255^3$ & $-960^3$ & $-5280^3$ & $-640320^3$ & \\
	$\psi$ & $32/57$ & $160/253$ & $85/133$ & $640/903$ & $33440/43617$ & $77265280/90856689$ & \\
	\bottomrule
	\end{tabular}
	\caption{Values of $j$ and $\psi$ at CM points of class number one.}
	\end{table}

	Take $\tau=\frac{1+\sqrt D}{2}$ for $D=-3,-7,-11$ in turn. The integrands below are real on the imaginary axis and have no poles there. Equation \eqref{aux_1} gives
	\begin{align*}
	(2\pi i)^3\int_0^{i\infty}\frac{E_4(z)}{j}\,dz
	 &=\frac{5}{32}L_{-3}(2),\\
	(2\pi i)^3\int_0^{i\infty}\frac{E_4(z)(19j-27000)}{(j+3375)^2}\,dz
	 &=\frac{10}{27}L_{-7}(2),\\
	(2\pi i)^3\int_0^{i\infty}\frac{E_4(z)(43j-196608)}{(j+32768)^2}\,dz
	 &=\frac{5}{32}L_{-11}(2).
	\end{align*}
	In weight six, \eqref{aux_6} gives\footnote{Here we use the familiar fact that $L_D(n)\in(\pi^n/\sqrt{|D|})\mathbb Q$ for fundamental $D<0$ and odd $n\geq3$.}
	\begin{align*}
	(2\pi i)^5\int_0^{i\infty}\frac{E_6(z)}{j}\,dz
	 &=\frac{7}{4}\zeta(3),\\
	(2\pi i)^5\int_0^{i\infty}\frac{E_6(z)(6491j^2-54631125j+12939750000)}{(j+3375)^3}\,dz
	 &=2304\zeta(3),\\
	(2\pi i)^5\int_0^{i\infty}\frac{E_6(z)(2129j^2-121077760j+112742891520)}{(j+32768)^3}\,dz
	 &=\frac{567}{4}\zeta(3).
	\end{align*}
	In weight eight, we obtain, for example,
		\begin{align*}
		(2\pi i)^7\int_0^{i\infty}\frac{E_8(z)(j-3072)}{j^2}\,dz
		&=90 L_{-3}(4),\\
		(2\pi i)^7\int_0^{i\infty}\frac{E_8(z)(13j^3-443556j^2+1610452125j-1119470625000)}{(j+3375)^4}\,dz
		&=240 L_{-7}(4).
	\end{align*}
	For $D=-8$ or $D=-12$, the integrand has a pole on $i\mathbb R_{>0}$. We therefore apply Theorem~\ref{thm:raising_int} to the path $\frac12+i\mathbb R_{>0}$. The resulting integrals are real, and we obtain
	\begin{align*}(2\pi i)^3\int_{1/2}^{i\infty} \frac{E_4(z)(101j-24000)}{(j-8000)^2}\,dz
	=-5 L_{-8}(2),\\
	(2\pi i)^3\int_{1/2}^{i\infty} \frac{E_4(z)(7j+30375)}{(j-54000)^2}\,dz
	= -\frac{5}{64} L_{-3}(2).
	\end{align*}
	For the last evaluation, we use the zeta series of a non-maximal order \cite{kani2012space},
	$$2\zeta(2s) E(\sqrt{-3},s) = 3^{s/2} \sum_{(m,n)\neq (0,0)} \frac{1}{(m^2+3n^2)^s} = 2\cdot3^{s/2}(1+2\cdot4^{-s})\zeta(s)L_{-3}(s).$$
	
	\begin{remark}
	At $D=-4$, the quotient $\psi$ is undefined at $\tau=i$. The local expansion method of Section~\ref{sec:local-cm} gives the central raises directly. Substituting these into Theorem~\ref{thm:raising_int} gives
	\begin{align*}
	\Re\left((2\pi i)^3\int_{0\to i\infty} \frac{E_4(z)}{j-1728}\,dz\right)
	&=-\frac{5}{54} L_{-4}(2),\\
	\Re\left((2\pi i)^5\int_{0\to i\infty}\frac{E_6(z)(13j+8640)}{(j-1728)^2}\,dz\right)
	&=-\frac{63}{4}\zeta(3).
	\end{align*}
	Here the integration path detours around the pole at $z=\sqrt{-1}$.
	\end{remark}

	When the class number exceeds $1$, substituting a CM point $\tau$ into \eqref{aux_1} and \eqref{aux_6} generally produces integrands in $\overline{\mathbb Q}[E_k](j)$. When the class group is $2$-torsion, taking suitable combinations gives rational integrands. We illustrate this with $D=-15$. Take $\tau_1=\frac{-1+\sqrt{-15}}2$ and $\tau_2=\frac{-1+\sqrt{-15}}4$, representing the principal and nonprincipal classes. The Hilbert class field is $\mathbb Q(\sqrt{-3},\sqrt5)$, so the nontrivial class character has $L$-function $L_{-3}(s)L_5(s)$. Consequently,
	$$
	\zeta(2s) E(\tau_{1} \text{ or } \tau_2,s)
	=\frac12\left(\frac{\sqrt{15}}2\right)^s
	\bigl(\zeta(s)L_{-15}(s)\mathbin{\pm}L_{-3}(s)L_5(s)\bigr),$$
	with the plus sign at $\tau_1$. The values
	$$
	j(\tau_1)=\frac{-191025-85995\sqrt5}{2},\qquad
	\psi(\tau_1)=\frac{21+8\sqrt5}{77}$$
	are conjugate over $\mathbb Q$ to the corresponding values at $\tau_2$. Taking the sum and difference of \eqref{aux_1} at these points gives
	\begin{align*}
	(2\pi i)^3\!\int_0^{i\infty}\!\frac{E_4(z)(785j^3-15219684j^2+28709816985j+101622325167000)}{(j^2+191025j-121287375)^2}\,dz
	 &=\frac23 L_{-15}(2),\\
	(2\pi i)^3\!\int_0^{i\infty}\!\frac{E_4(z)(179j^3-3517560j^2+1866331125j-25805101905000)}{(j^2+191025j-121287375)^2}\,dz
	 &=\frac{16}{245}L_{-3}(2),
	\end{align*}
	The common denominator is the square of the minimal polynomial $(j-j(\tau_1))(j-j(\tau_2))$ of $j(\tau_i)$.
	
	\subsection{Examples on $\Gamma_0(2)^+, \Gamma_0(3)^+$}\label{sec:fricke}
	For $N=2,3$, let $\varepsilon=\pm1$ denote the eigenvalue of the Fricke involution $W_N$ on forms for $\Gamma_0(N)$.
	Choose the Hauptmodul
	$$t_N(\tau) :=\begin{cases}\frac{\eta^{24}(\tau)}{\eta^{24}(2\tau)} + 128 + 4096 \frac{\eta^{24}(2\tau)}{\eta^{24}(\tau)}, \quad & N=2, \\
	\frac{\eta^{12}(\tau)}{\eta^{12}(3\tau)} + 54 + 729 \frac{\eta^{12}(3\tau)}{\eta^{12}(\tau)}, \quad & N=3.
	 \end{cases}$$
	 Define the almost holomorphic form of weight $0$ by $$\Psi:=\frac{1}{4\pi}\left(\frac{Dt_N}{t_N}\right)^{-2}\sfR_2\left(\frac{Dt_N}{t_N}\right).$$
	In \eqref{G_def} take the Eisenstein series
	$$g_{k,N}^{\varepsilon}(\tau)
	=\frac{E_k(\tau)+\varepsilon N^{k/2}E_k(N\tau)}{1+\varepsilon N^{k/2}},$$
	and denote the resulting kernel by $G_{k,N}^{\varepsilon}$. 
	
	Write $$
	\rho_2=\left(\frac{\eta(\tau)}{\eta(2\tau)}\right)^{24},\qquad
	\rho_3=\left(\frac{\eta(\tau)}{\eta(3\tau)}\right)^{12},\qquad
	b_2=64,\quad b_3=27.$$
	Then $t_N(\tau)=\rho_N+2b_N+b_N^2/\rho_N$. Put $T=t_N(\tau)$ and
	$$X :=\frac{T}{T-t_N(z)},\qquad U :=\frac{T}{T-4b_N},\qquad
	B:=\frac{\rho_N-b_N}{\rho_N+b_N},\qquad U=B^{-2}.$$
	In weight $4$, both signs occur for each $N=2,3$. The central raises are
	\begin{align*}
	\sfR_\tau G_{4,N}^{+}(z,\tau)
	 &=-4\pi\,g_{4,N}^{+}(z)\,X B^2\left(X-U-\Psi\right),\\
	\sfR_\tau G_{4,N}^{-}(z,\tau)
	 &=-4\pi\,g_{4,N}^{-}(z)\,X B\left(X-\frac{U+1}{2}-\Psi\right).
	\end{align*}
	In weight $6$, the plus eigenspace has trivial cusp space for both levels.
	Let $e_2=4$ and $e_3=6$ be the respective elliptic orders above $T=0$. Then
	\begin{align*}
	\sfR_\tau^2 G_{6,N}^{+}(z,\tau)
	={}&(4\pi)^2 g_{6,N}^{+}(z)\,X B^2
	\biggl[2X^2-(1+2U+3\Psi)X\\[-2pt]
	&\hspace{35mm}{}+3\left(\Psi+\frac U2\right)^2+\frac U4+\frac{U-1}{e_N^2}\biggr].
	\end{align*}
	For $N=3$, the minus eigenspace contains a cusp form. The remaining eigenspace with trivial cusp space is the minus eigenspace at $N=2$, for which
	\begin{align*}
	\sfR_\tau^2 G_{6,2}^{-}(z,\tau)
	={}&(4\pi)^2 g_{6,2}^{-}(z)\,X B^3
	\biggl[2X^2-3(U+\Psi)X\\[-2pt]
	&\hspace{23mm}{}+3\Psi^2+\frac{3(3U-1)}{2}\Psi+\frac{24U^2-11U+3}{16}\biggr].
	\end{align*}
	The corresponding real-analytic Eisenstein series can be expressed in terms of the level-one series $E(\tau,s)$ from \eqref{SL2_eis} as
	$$\mathscr{E}^+_N(\tau,s) := \frac{E(N\tau,s)+ E(\tau,s)}{N^s+1},\qquad \mathscr{E}^-_N(\tau,s) := \frac{E(N\tau,s)- E(\tau,s)}{N^s-1}.$$
	At a CM point $\tau$ where $\Psi$ is defined, we have $t_N(\tau)\in\mathbb Q\implies\Psi(\tau)\in\mathbb Q$. Tables~\ref{level2_rational_point} and~\ref{level3_rational_point} list all $\Gamma_0(N)^+$-orbits of such points.

	\begin{table}[htbp]
	\centering
	\renewcommand{\baselinestretch}{1}
	\fontsize{6}{7.5}\selectfont
	\setlength{\tabcolsep}{3pt}
	\renewcommand{\arraystretch}{1.05}
	\begin{tabular}{@{}c|*{8}{c}@{}}
	\toprule
	$\tau$ & $\frac{1+i}{2}$ & $\frac{\sqrt{-2}}{2}$ & $\frac{-1+\sqrt{-3}}{2}$ & $\frac{1+\sqrt{-5}}{2}$ & $\frac{1+\sqrt{-7}}{2}$ & $\frac{1+3i}{2}$ & $\frac{1+\sqrt{-13}}{2}$ & $\frac{1+5i}{2}$\\
	$t_2(\tau)$ & $0$ & $256$ & $-144$ & $-1024$ & $-3969$ & $-12288$ & $-82944$ & $-6635520$\\
	$\Psi(\tau)$ & $1/4$ & -- & $3/25$ & $-1/20$ & $-392/4225$ & $-19/196$ & $-113/1300$ & $-6599/103684$\\
	\midrule
	$\tau$ & $\frac{1+\sqrt{-37}}{2}$ & $\frac{1+\sqrt{-7}}{4}$ & $i$ & $\frac{\sqrt{-6}}{2}$ & $\frac{\sqrt{-10}}{2}$ & $\frac{3\sqrt{-2}}{2}$ & $\frac{\sqrt{-22}}{2}$ & $\frac{\sqrt{-58}}{2}$\\
	$t_2(\tau)$ & $-199148544$ & $81$ & $648$ & $2304$ & $20736$ & $614656$ & $2509056$ & $24591257856$\\
	$\Psi(\tau)$ & $-162833/3111700$ & $88/175$ & $-23/49$ & $-3/16$ & $-17/160$ & $-361/4800$ & $-1331/19600$ & $-8029841/192119200$\\
	\bottomrule
	\end{tabular}
	\caption{CM values of $t_2$ and $\Psi$ on $\Gamma_0(2)^+$, taken from \cite[pp.~7--8]{cohen2021rational}.}
	\label{level2_rational_point}
	\end{table}

	\begin{table}[htbp]
	\centering
	\renewcommand{\baselinestretch}{1}
	\fontsize{6}{7.5}\selectfont
	\setlength{\tabcolsep}{3pt}
	\renewcommand{\arraystretch}{1.05}
	\begin{tabular}{@{}c|*{7}{c}@{}}
	\toprule
	$\tau$ & $\frac{3+\sqrt{-3}}{6}$ & $\frac{\sqrt{-3}}{3}$ & $\frac{\sqrt{-6}}{3}$ & $\frac{2\sqrt{-3}}{3}$ & $\frac{\sqrt{-15}}{3}$ & $\frac{2+\sqrt{-2}}{6}$ & $\frac{1+\sqrt{-11}}{6}$\\
	$t_3(\tau)$ & $0$ & $108$ & $216$ & $1458$ & $3375$ & $8$ & $64$\\
	$\Psi(\tau)$ & $1/6$ & -- & $-2/3$ & $-13/75$ & $-50/363$ & $6/25$ & $21/22$\\
	\midrule
	$\tau$ & $\frac{3+\sqrt{-15}}{6}$ & $\frac{3+3\sqrt{-3}}{6}$ & $\frac{3+\sqrt{-51}}{6}$ & $\frac{3+5\sqrt{-3}}{6}$ & $\frac{3+\sqrt{-123}}{6}$ & $\frac{3+\sqrt{-147}}{6}$ & $\frac{3+\sqrt{-267}}{6}$\\
	$t_3(\tau)$ & $-27$ & $-192$ & $-1728$ & $-8640$ & $-110592$ & $-326592$ & $-27000000$\\
	$\Psi(\tau)$ & $2/15$ & $-1/50$ & $-11/102$ & $-17/162$ & $-527/6150$ & $-1427/18150$ & $-87659/1500006$\\
	\bottomrule
	\end{tabular}
	\caption{CM values of $t_3$ and $\Psi$ on $\Gamma_0(3)^+$, taken from \cite[pp.~7--8]{cohen2021rational}.}
	\label{level3_rational_point}
	\end{table}
	
	At the elliptic point above $t_N(\tau)=0$, the central raises of the plus kernels are multiples of $g_{k,N}^+(z)/t_N(z)$. Taking $\tau=\frac{1+i}{2}$ for $N=2$ and $\tau=\frac{3+\sqrt{-3}}{6}$ for $N=3$ gives the following integrals.
	\begin{table}[H]
	\centering
			\caption{Integrals at $t_N(\tau)=0$ for the Fricke plus eigenspace.}
	\renewcommand{\arraystretch}{1.2}
	\setlength{\tabcolsep}{12pt}
	\begin{tabular*}{\textwidth}{@{\extracolsep{\fill}}lcc@{}}
	\toprule
	Integral & $N=2$ & $N=3$\\[4pt]
	\midrule
	$\displaystyle (2\pi i)^3\int_0^{i\infty}\frac{g_{4,N}^{+}(z)}{t_N(z)}\,dz$
	& $L_{-4}(2)$ & $3L_{-3}(2)$\\[12pt]
	$\displaystyle (2\pi i)^5\int_0^{i\infty}\frac{g_{6,N}^{+}(z)}{t_N(z)}\,dz$
	& $21\zeta(3)$ & $72\zeta(3)$\\[6pt]
	\bottomrule
	\end{tabular*}

	\end{table}

	For example, write $t=t_N(z)$ and take $N=2$ and $\tau=\frac{1+\sqrt{-13}}2$. In weights $4$ and $6$, respectively, we obtain
	$$\begin{aligned}(2\pi i)^3 \int_0^{i\infty} g_{4,2}^+(z)\frac{91t-746496}{(t+82944)^2}\,dz &= \frac14 L_{-52}(2),\\
		(2\pi i)^3 \int_0^{i\infty} g_{4,2}^-(z)\frac{79t-635904}{(t+82944)^2}\,dz &= -\frac5{27} L_{-4}(2), \\
	(2\pi i)^5 \int_0^{i\infty} g_{6,2}^+(z)\frac{25591t^2-3416961024t+5593201901568}{(t+82944)^3}\,dz &=3171 \zeta(3), \\
	(2\pi i)^5 \int_0^{i\infty} g_{6,2}^-(z)\frac{7t^2-935424t+1656225792}{(t+82944)^3}\,dz &= -\frac98 L_{13}(3).
	\end{aligned}$$

	\section{Non-central raises}\label{sec:non-central}
	\subsection{Local expansions at CM points}\label{sec:local-cm}
	For a negative fundamental discriminant $D$, let $h$ be the class number of the imaginary quadratic field of discriminant $D$, let $w_D$ be the number of roots of unity in that field, and put $h':=\frac{2h}{w_D}$.
	Writing $\chi_D(r)=\left(\frac{D}{r}\right)$ for the associated quadratic character, define the Chowla--Selberg period \cite[p.~84]{bruinier20081} by
	\begin{equation}\label{eq:chowla_selberg_period}
		\Omega_D:=\frac{1}{\sqrt{2\pi|D|}}
		\left(\prod_{r=1}^{|D|-1}
		\Gamma\left(\frac{r}{|D|}\right)^{\chi_D(r)}\right)^{\!1/(2h')}.
	\end{equation}
	
	Let $\tau_0\in\mathbb H$, and let $f$ be a modular form of weight $k$ that is holomorphic on $\mathbb H$. Recall the expansion from \cite[Proposition~17]{bruinier20081} and \cite{bogo2024laurent},
	\begin{equation}\label{raises_Taylor}
	(1-w)^{-k} f\left(\frac{\tau_0 - \overline{\tau_0} w}{1-w}\right)
	=\sum_{n\geq0}(\sfR_k^n f)(\tau_0)\frac{( (\Im \tau_0)w)^n}{n!},\qquad |w|<1.
	\end{equation}
	For a meromorphic form regular at $\tau_0$, \eqref{raises_Taylor} holds up to the nearest pole in the $w$-disk. If $f$ is a modular form with algebraic Fourier coefficients and $\tau_0 \in\mathbb Q(\sqrt D)\cap\mathbb H$ is a regular point, put $\omega=-4\pi(\Im\tau_0)\Omega_D^2w$. Then
	$$(1-w)^{-k}f\left(\frac{\tau_0 - \overline{\tau_0} w}{1-w}\right) \frac{1}{\Omega_D^k}
	=\sum_{n\geq0}\frac{(\partial^n f)(\tau_0)}{\Omega_D^{k+2n}}\frac{\omega^n}{n!},\qquad \partial := \frac{-1}{4\pi} \sfR, 
	\qquad \frac{(\partial^n f)(\tau_0)}{\Omega_D^{k+2n}}\in\overline{\mathbb Q},$$
	by \cite[Section~6.3]{bruinier20081}. Table~\ref{tab:cm-expansions} follows from the CM values of $E_2^*,E_4,E_6$ and the Ramanujan differential identities.
	\begin{table}[htbp]
	\centering
	\caption{Expansions of $\Omega_D^{-k}(1-w)^{-k}E_k\left(\frac{\tau_0 - \overline{\tau_0} w}{1-w}\right)$ at the CM point with discriminant $D$, with $\omega = -4\pi(\Im\tau_0)\Omega_D^2w$.}
	\label{tab:cm-expansions}
	\small
	\begin{tabular}{@{}rrl@{}}
	\toprule
	$D$ & $k$ & Expansion in $\omega=-4\pi(\Im \tau_0)\Omega_D^2w$\\
	\midrule
	$-3$ & $4$ & $-8\sqrt3\,\omega+\frac53\omega^4-\frac{2}{21\sqrt3}\omega^7
	+\frac{1}{567}\omega^{10}-\frac{64}{1216215\sqrt3}\omega^{13}+O(\omega^{14})$\\
	& $6$ & $24\sqrt3-28\omega^3+\frac{7\sqrt3}{5}\omega^6
	-\frac{17}{135}\omega^9+\frac{311}{44550\sqrt3}\omega^{12}+O(\omega^{14})$\\
	\midrule
	$-4$ & $4$ & $12+10\omega^2+\frac54\omega^4+\frac14\omega^6+\frac{19}{1344}\omega^8
	+\frac{31}{13440}\omega^{10}+\frac{433}{3548160}\omega^{12}+O(\omega^{14})$\\
	& $6$ & $-72\omega-28\omega^3-\frac{42}{5}\omega^5-\frac{21}{20}\omega^7
	-\frac{29}{160}\omega^9-\frac{13}{800}\omega^{11}-\frac{239}{114400}\omega^{13}+O(\omega^{14})$\\
	\midrule
	$-7$ & $4$ & $15-\frac{48}{\sqrt7}\omega+\frac{40}{7}\omega^2-\frac{120}{7\sqrt7}\omega^3
	+\frac{10}{7}\omega^4-\frac{10}{7\sqrt7}\omega^5+\frac{19}{49}\omega^6+O(\omega^7)$\\
	& $6$ & $27\sqrt7-72\omega+36\sqrt7\,\omega^2-44\omega^3+9\sqrt7\,\omega^4
	-\frac{111}{7}\omega^5+\frac{813}{70\sqrt7}\omega^6+O(\omega^7)$\\
	\bottomrule
	\end{tabular}
	\end{table}

	\begin{example}
	For $\Gamma=\SL_2(\mathbb Z)$ and $k\in\{4,6,8,10,14\}$, the kernel \eqref{G_def} is
	$$
	G_k(z,\tau)=-\frac{E_k(z)E_{14-k}(\tau)}{\Delta(\tau)(j(z)-j(\tau))}.$$
	Write $j=j(z)$. Since $G_k$ has weight $2-k$ in $\tau$, define its normalized expansion $A_{k,\tau_0}$ by
	$$\Omega_D^{k-2}(1-w)^{k-2}G_k(z,\frac{\tau_0 - \overline{\tau_0} w}{1-w})=E_k(z)A_{k,\tau_0}(\omega;j).$$
	From \eqref{raises_Taylor}, its coefficient of $\omega^r$ gives
	\begin{equation}\label{eq:kernel-cm-coeff}
	\left[(\sfR_{2-k,\tau}^rG_k)(z,\tau)\right]_{\tau = \tau_0}
	=r!(-4\pi)^r\Omega_D^{2-k+2r}\times  E_k(z)\times [\omega^r]A_{k,\tau_0}(\omega;j).
	\end{equation}
	At $\tau_0 = \sqrt{-1}$, Table~\ref{tab:cm-expansions} gives
	\begin{align*}
	A_{4,\tau_0}(\omega;j)&=\frac{864}{j-1728}\,\omega+
	\frac{48(31j+39744)}{(j-1728)^2}\,\omega^3+O(\omega^5),\\
	A_{6,\tau_0}(\omega;j)&=-\frac{144}{j-1728}
	-\frac{24(13j+8640)}{(j-1728)^2}\,\omega^2+O(\omega^4).
	\end{align*}
	In particular, $G_4(z,i)=(\sfR_\tau G_6)(z,i)=0$ and
	\begin{align*}
	G_6(z,i)&=-\frac{144\,\Omega_{-4}^{-4} E_6(z)}{j-1728},\qquad (\sfR_\tau G_4)(z,i)=-4\pi\,\frac{864 E_4(z)}{j-1728},\\
	(\sfR_\tau^2 G_6)(z,i)&=-48(4\pi)^2\,\frac{(13j+8640)E_6(z)}{(j-1728)^2}.
	\end{align*}
	At $\tau_0=(1+\sqrt{-7})/2$, the first three coefficients are
	\begin{equation}\label{aux_2}
	\begin{aligned}
	A_{4,\tau_0}(\omega;j)
	&=\frac{405\sqrt7}{j+3375}-\frac{189(19j-27000)}{(j+3375)^2}\,\omega\\
	&\quad+\frac{27(1399j^2-9565425j+6032475000)}{2\sqrt7(j+3375)^3}\,\omega^2+O(\omega^3).
	\end{aligned}
	\end{equation}
	\end{example}

	\subsection{Examples of non-central raises}
	We retain the notation of Sections~\ref{sec:preliminaries} and~\ref{sec:kernel-integrals} and put $m=k/2$. For a finite singular cusp $\alpha$, recall that
	\[
	I_\alpha(\tau)=\frac{(2\pi i)^{k-1}}{(k-2)!}\int_\alpha^{i\infty}G(z,\tau)\,dz.
	\]
	Write $\tau=x+iy$. On each connected component of $\mathcal T_\alpha$, $I_\alpha$ is holomorphic, so $\sfL I_\alpha=0$. Define
	\[
	F_r(\tau)=\sfR_{2-k,\tau}^r I_\alpha(\tau)
	=\frac{(2\pi i)^{k-1}}{(k-2)!}\int_\alpha^{i\infty}\sfR_{2-k,\tau}^rG(z,\tau)\,dz.
	\]
	Since $F_{m-1-r}$ has weight $-2r$, we have $\sfC F_{m-1-r}=y^{-2r}\overline{F_{m-1-r}}$. Lemma~\ref{lem:non_central} gives
	\begin{equation}\label{non_central_raise_eq}
	2\sfR^r(\Re F_{m-1})=F_{m-1+r}
	+\frac{(m+r-1)!}{(m-r-1)!}\,y^{-2r}\overline{F_{m-1-r}},
	\qquad 0\leq r\leq m-1.
	\end{equation}
	On the other hand, Theorem~\ref{thm:raising_int} gives
	$$
	\Re F_{m-1}=\frac{(4\pi)^{k-1}(m-1)!}{2(k-1)!}\,
	c_\alpha^{k-2}\,\mathscr E_{\alpha,\chi}(\tau,m).$$
	Recall that
	$$
	\mathscr E_{\alpha,\chi}(\tau,s)
	=\sum_{\gamma\in\Gamma_\alpha\backslash\Gamma}\overline{\chi(\gamma)}
	\bigl(y^s|_0\,\sigma_\alpha^{-1}\gamma\bigr)(\tau).$$
	Let $(c_\gamma,d_\gamma)$ be the bottom row of $\sigma_\alpha^{-1}\gamma$. Since $\sfR_0^r y^s=(s)_r y^{s-r}$, where $(s)_r$ is the rising factorial,
	\[
	\sfR_0^r\mathscr E_{\alpha,\chi}(\tau,s)
	=(s)_r y^{s-r}\sum_{\gamma\in\Gamma_\alpha\backslash\Gamma}
	\overline{\chi(\gamma)}\,
	\frac{(c_\gamma\overline{\tau}+d_\gamma)^{\,2r}}{|c_\gamma\tau+d_\gamma|^{2s+2r}}.
	\]
	In particular, for the level-one Eisenstein series \eqref{SL2_eis},
	\begin{equation}\label{real_Eis_raises}
	\sfR_0^r E(\tau,s)=(s)_r\frac{y^{s-r}}{2\zeta(2s)}
	\sum_{(u,v)\ne(0,0)}\frac{(u\overline\tau+v)^{2r}}{|u\tau+v|^{2s+2r}}.
	\end{equation}

	\begin{example}\label{ex:minus-seven}
	Take $\Gamma=\SL_2(\mathbb Z)$, $\alpha=0$, $k=4$, and $\tau_0=\frac{1+\sqrt{-7}}{2}$. For $r=1$, \eqref{non_central_raise_eq} reads
	$$2\sfR(\Re F_1)=F_2+2y^{-2}\overline{F_0}.$$
	At $\tau_0$, $F_0$ and $F_2$ are real by \eqref{aux_2}. From \eqref{real_Eis_raises} with $s=2$ and $r=1$, the left-hand side is
	\begin{equation}\label{eq:raised-E-minus-seven}
	\frac{480\sqrt7}{\pi}\sum_{(u,v)\ne(0,0)}
	\frac{(u\overline{\tau_0}+v)^2}{|u\tau_0+v|^6}
	=\frac{960\sqrt7}{\pi}L(g,3),
	\end{equation}
	where the weight-three CM cusp form of level $7$ is
	$$g=\frac12\sum_{u,v\in\mathbb Z}(u\tau_0+v)^2 q^{2u^2+uv+v^2}
	\in\S_3(7,\chi_{-7}).$$
	The right-hand side at $\tau_0$ is
$$\frac{(2\pi i)^3}{2}\int_0^{i\infty}(\sfR_\tau^2G_4)(z,\tau_0)\,dz
	+\frac{4(2\pi i)^3}{7}\int_0^{i\infty}G_4(z,\tau_0)\,dz.$$
	Substituting \eqref{aux_2} gives
	\begin{multline*}
	\frac{560}{\pi}L(g,3)
	=135\,\Omega_{-7}^{-2}(2\pi i)^3\int_0^{i\infty}\frac{E_4(z)}{j+3375}\,dz\\
	+18\pi^2\Omega_{-7}^2(2\pi i)^3\int_0^{i\infty}E_4(z)
	\frac{1399j^2-9565425j+6032475000}{(j+3375)^3}\,dz.
	\end{multline*}
	\end{example}

	\begin{example}
	Again take $\Gamma=\SL_2(\mathbb Z)$ and $\alpha=0$, now with $k=8$ and $\tau_0=\frac{1+\sqrt{-3}}{2}$. The kernel expansion is
$$A_{8,\tau_0}(\omega;j)
	=\frac{24\sqrt3}{j}-\frac{36(j-3072)}{j^2}\,\omega^3
	+\frac{\sqrt3 (227j^2-4078080j+7644119040)}{45j^3}\,\omega^6+O(\omega^9).$$
	For $r=3$, \eqref{non_central_raise_eq} gives $2\sfR^3(\Re F_3)=F_6+720y^{-6}\overline{F_0}$. At $\tau_0$, equation~\eqref{real_Eis_raises} evaluates its left-hand side as
	\begin{equation}\label{eq:raised-E-minus-three}
	\frac{5529600\sqrt3}{\pi}\sum_{(u,v)\ne(0,0)}
	\frac{(u\overline{\tau_0}+v)^6}{|u\tau_0+v|^{14}}
	=\frac{33177600\sqrt3}{\pi}L(g,7),
	\end{equation}
	where the weight-seven CM cusp form of level $3$ is
	$$g=\frac16\sum_{u,v\in\mathbb Z}(u\tau_0+v)^6 q^{u^2+uv+v^2}
	\in\S_7(3,\chi_{-3}).$$
	Substituting the constant and sixth-order coefficients into the right-hand side gives
	\begin{multline*}
	\frac{33177600}{\pi}L(g,7)
	=\frac{512}{9}\,\Omega_{-3}^{-6}(2\pi i)^7
	\int_0^{i\infty}\frac{E_4(z)^2}{j}\,dz\\
	+\frac{(4\pi)^6}{45}\,\Omega_{-3}^6(2\pi i)^7
	\int_0^{i\infty}\frac{E_4(z)^2 (227j^2-4078080j+7644119040)}{j^3}\,dz.
	\end{multline*}
	\end{example}

	\bibliographystyle{plain} 
	\bibliography{../ref.bib} 
	
\end{document}